\documentclass[12pt]{article}

\usepackage{amsmath}
\usepackage{amssymb}
\usepackage{latexsym}

\newtheorem{teor}{Theorem}[section]

\newtheorem{cor}[teor]{Corollary}
\newtheorem{obs}[teor]{Remark}

\newtheorem{exem}[teor]{Example}
\newtheorem{algor}[teor]{Algorithm}
\newtheorem{prop}[teor]{Proposition}

\newfont{\Mb}{msbm10}
\newcommand{\C}{\mbox{\Mb\symbol{67}}}
\newcommand{\R}{\mbox{\Mb\symbol{82}}}

\newcommand{\Z}{\mbox{\Mb\symbol{90}}}
\newcommand{\Q}{\mbox{\Mb\symbol{81}}}

\newcommand{\New}{\mathcal{N}}
\newcommand{\supp}{\mathop{\rm supp}\nolimits}
\newcommand{\ord}{\mathop{\rm ord}\nolimits}
\newcommand{\conv}{\mathop{\rm conv}\nolimits}
\newcommand{\dv}{\mathbf{div}}

\begin{document}
\setcounter{equation}{0}
\setcounter{figure}{0}
\setcounter{table}{0}

%%%%%%%%%%%%%%%%%%%%%%%%%%%%%%%%%%%%%%%%%%%%%%%%%%%%%%%%%%%%%%%%%%%%%
\hspace\parindent
\thispagestyle{empty}

\bigskip
\bigskip
\bigskip
\begin{center}
{\LARGE \bf Prescribing the Cofactor: Computing}
\end{center}
\begin{center}
{\LARGE \bf Darboux Polynomials of Planar Polynomial}
\end{center}
\begin{center}
{\LARGE \bf Vector Fields from Local Data}
\end{center}
\begin{center}
{\LARGE \bf at the Singularities}
\end{center}

\bigskip

\begin{center}
{\large
$^a$L.G.S. Duarte, $^a$I.M. Fagundes, $^a$S. Martins and $^{a,*}$L.A.C.P. da Mota
\footnote{$^*$Corresponding author: lacpdamota@gmail.com. E-mails:
lgsduarte@gmail.com, isabellyfagundes264@gmail.com,
samuelmartins.080815@gmail.com and lacpdamota@gmail.com}
}
\end{center}

\bigskip
\centerline{\it $^a$ Universidade do Estado do Rio de Janeiro,}
\centerline{\it Instituto de F\'{\i}sica, Depto. de F\'{\i}sica Te\'orica,}
\centerline{\it 20559-900 Rio de Janeiro -- RJ, Brazil}

\bigskip\bigskip
\bigskip
\bigskip

\abstract{The computational bottleneck of the Darboux--Prelle--Singer approach is
the {\em quadratic} algebraic system produced by the defining equation
$D(p)=q\,p$ of a Darboux polynomial, in which the eigenpolynomial $p$ and its
cofactor $q$ are unknown simultaneously. Here we show that the cofactor is not a
free continuum of unknowns: it is rigidly constrained by {\em local} data
attached to the singularities of the vector field. We combine three facts:
(i) the Newton polytope of $q$ is contained in the Newton polytope of $D$, a
result of G. Ch\`eze; (ii) on every face of
that polytope the corresponding quasi-homogeneous leading part of $q$ belongs to
an explicitly computable finite set, which simultaneously prescribes the Newton
polytope of $p$ and its boundary coefficients; and (iii) at every finite singular
point $s$ of $D$ one has $q(s)=k_1\lambda_1+k_2\lambda_2$, where $\lambda_1,
\lambda_2$ are the eigenvalues of the Jacobian at $s$ and $k_1,k_2$ are
non-negative integers with $k_1+k_2=\ord_s(p)$, a statement known for
non-degenerate and elementary degenerate singular points which we prove for all
of them. Since $D(p)=q\,p$ becomes
{\em linear} in $p$ once $q$ is prescribed, these results replace one large
quadratic system by a finite enumeration of much smaller problems, which are
linear whenever the face stage leaves no interior coefficient of $q$ free; with
the closing step carried out exactly, the enumeration is complete for each
degree bound. We formulate
the resulting semi algorithm ($SCoPe$), show that the polynomial Linear
Prelle--Singer method is exactly the particular case $q=\dv(D)$ and that its
other forms are prescriptions of the same kind, explain how the scheme meshes
with the associated-vector-field machinery of \cite{Nosjde2021}, bound the size
of the enumeration a priori, and report on a Maple implementation whose
certificates are re-verified by an independent SymPy script. A further
consequence of the spectral result turns one of the closing steps into a
robust-regression problem rather than a search: the cofactor vanishes at every
singular point off the curve, so whenever it is nonzero at only a minority of
the singular points the conditions that determine it hold on a majority of
them.
}

\bigskip
\bigskip
\bigskip

{\it Keywords: Liouvillian first integrals, Planar polynomial vector fields,
Darboux--Prelle--Singer methods, Darboux polynomials, Newton polytope,
Cofactors}

{\bf MSC 2020:} 34A05, 34C14, 37C10, 68W30

\newpage

%%%%%%%%%%%%%%%%%%%%%%%%%%%%%%%%%%%%%%%%%%%%%%%%%%%%%%%%%%%%%%%%%%%%%
\section*{Introduction}
\label{intro}

Let
\begin{equation}
\label{sd2}
\left\{ \begin{array}{l}
\dot{x} = N(x,y), \\
\dot{y} = M(x,y),
\end{array} \right.
\end{equation}
be a polynomial planar dynamical system, $M,N \in \C[x,y]$ coprime, and let
$D \equiv N\,\partial_x + M\,\partial_y$ be the associated {\em Darboux
operator}. Within the Darboux--Prelle--Singer (DPS) approach
\cite{Dar,PrSi,Sin,Chr,Nosjpa2002-2,Nosjcam2005,Noscpc2007} the search for a
Liouvillian first integral of (\ref{sd2}) is reduced to the construction of an
integrating factor built out of {\em Darboux polynomials}, i.e. polynomials $p$
obeying
\begin{equation}
\label{dpeq}
D(p) = q\,p , \qquad q \in \C[x,y], \quad \deg(q) \le d-1,
\end{equation}
where $d \equiv \max(\deg M,\deg N)$ and $q$ is the {\em cofactor} of $p$.

Everything else in the DPS chain is linear or a quadrature; equation
(\ref{dpeq}) is the hard step. Solved by the method of undetermined
coefficients (MUC), it produces a {\em quadratic} algebraic system in the
coefficients of $p$ {\em and} of $q$ jointly, whose number of unknowns,
$(n+1)(n+2)/2+d(d+1)/2$ for $\deg p \le n$, makes the Gr\"obner-type
algorithms needed to solve it costly as soon as $d$ and $n$ are moderately
large. Improving this situation has been the object of a considerable
body of work: G. Ch\`eze \cite{Che} eliminates the cofactor altogether by
factoring the extactic curve of J.V. Pereira \cite{Per}, obtaining a
polynomial-time algorithm for bounded degrees; A. Bostan, G. Ch\`eze, T. Cluzeau
and J.-A. Weil \cite{BoChClWe}, following A. Ferragut and H. Giacomini
\cite{FeGi}, replace quadratic systems by linear ones for rational first
integrals; G. Ch\`eze and T. Combot \cite{ChCo} bypass Darboux polynomials
entirely; A. Ferragut and A. Gasull \cite{FeGa} develop several techniques that
{\em simplify} the expression of the cofactor, among them a birational
normalisation producing a triangular chain of linear problems; M.V. Demina
\cite{Dem} determines the cofactor in closed form from the Puiseux series of the
solutions near infinity.

In \cite{Nosjde2021} we took a different route: we introduced a second
polynomial vector field $D_1$, defined by $D_1(R_0)=0$ where $R_0$ is the
integrating factor of $D_0$, which shares with $D_0$ the Darboux polynomials
present in $R_0$; the relation $M_0N_1-M_1N_0 = {\cal I}\,\dv(D_0)$, with
${\cal I}$ an inverse integrating factor of $D_1$ equal (in the regular case) to
the product $\prod_i p_i$ of the Darboux polynomials of $R_0$, splits the
computation into cheaper pieces. More recently \cite{LPS} we observed that if
one {\em prescribes} the cofactor to be $\dv(D)$ then (\ref{dpeq}) becomes a
purely linear problem, whose solutions are exactly the polynomial inverse
integrating factors of $D$; this is the Linear Prelle--Singer ($LPS$) method in
its basic, polynomial form. Its rational and algebraic variants, and its
Jacobi-multiplier route for second-order equations, turn out to prescribe the
cofactor as well (Remark \ref{lpsvariants}).

The present paper grew out of a very simple question suggested by $LPS$:
{\em which cofactors are possible at all?} Our answer is that the cofactor is
an essentially {\em discrete} datum, determined by local information attached to
the singularities of $D$ -- those on the toric boundary (the faces of the Newton
polytope) and those in the finite plane. Concretely, we use three results --
one due to G. Ch\`eze, one an elementary instance of standard leading-part
arguments, and one extending a theorem of J. Chavarriga, H. Giacomini and
M. Grau -- and the contribution of the paper is the way they are combined into
an algorithm.

\begin{itemize}

\item {\bf The Newton bound} (Theorem \ref{newtonbound}; this one is not ours,
it is Proposition 6 of \cite{ChezeSparse}). If
$\New(D) \equiv \conv\big((\supp N - (1,0)) \cup (\supp M - (0,1))\big)$ then
every cofactor of $D$ satisfies $\New(q) \subseteq \New(D)$. Since
$\deg q \le d-1$ is the particular case of the weight $w=(1,1)$, this refines the
classical degree bound; for sparse vector fields the gain is dramatic. It also
supplies a rigorous justification for the heuristic used in \cite{Nosjde2021},
namely that the monomials of a cofactor tend to be among those of $\dv(D)$.
In \cite{ChezeSparse} the polytope is used to {\em count}: the number $B$ of its
lattice points replaces the degree in the theorems of Darboux and Jouanolou, so
that $B+1$ irreducible Darboux polynomials already force a Darboux first
integral. We use it instead to {\em parametrise}, as the ansatz on which the
two results that follow then operate. A short independent proof is given in
Section \ref{newtonsec}.

\item {\bf The face equations} (Theorems \ref{facedic} and \ref{facestruct};
an elementary instance of standard leading-part arguments, see Remark
\ref{faceprior}). For
every weight $w$ the $w$-leading parts obey $D^w(p^w)=q^w\,p^w$ whenever
$D^w(p^w) \ne 0$, and $\nu_w(q) < \rho_w$ otherwise. In the first alternative the
irreducible factors of $p^w$ all divide the explicit quasi-homogeneous form
$\Delta_w$, so that the pairs $(p^w,q^w)$ form a finite, computable list. Each
choice prescribes the coefficients of $q$ on a face of $\New(D)$ {\em and} the
corresponding face of $\New(p)$ together with the boundary coefficients of $p$.

\item {\bf The spectral conditions} (Theorem \ref{spectral}). At a finite
singular point $s$ of $D$, with $\lambda_1,\lambda_2$ the eigenvalues of the
Jacobian, $q(s)=k_1\lambda_1+k_2\lambda_2$ with $k_1,k_2 \in \Z_{\ge 0}$ and
$k_1+k_2=\ord_s(p)$. In particular $q(s)=0$ whenever $p(s)\ne 0$. For
non-degenerate and elementary degenerate singular points with distinct
eigenvalues this is Theorem 13 of \cite{ChGiGr}; the proof we give, through the
action of the linear part on homogeneous forms, needs no hypothesis on $s$ and
is in the spirit of the work of S. Walcher \cite{Wal} and of C. Christopher,
J. Llibre, C. Pantazi and X. Zhang \cite{ChLlPaZh} on the Poincar\'e problem.
What we add is its systematic use as a {\em constructive} interpolation
constraint rather than as an obstruction.

\end{itemize}

Taken together these results turn the quadratic problem (\ref{dpeq}) into a
finite enumeration of linear problems, which is the content of the semi
algorithm we call $SCoPe$ ({\em Singularity-based COfactor PrEscription}). The
paper is organised as follows. Section \ref{prelim} fixes notation and recalls
what we need from the DPS approach. Sections \ref{newtonsec}, \ref{facesec} and
\ref{specsec} contain the three results above. Section \ref{algsec} assembles
them into the algorithm, shows that $LPS$ is the case $q=\dv(D)$, and explains
how the scheme meshes with \cite{Nosjde2021}; the structure of the polynomial
${\cal I}$ of that reference, and what it implies for the reach of $LPS$, are
the subject of a companion note \cite{Note}. Section \ref{exsec} reports on the
implementation and the experiments. Section \ref{conclu} concludes.

%%%%%%%%%%%%%%%%%%%%%%%%%%%%%%%%%%%%%%%%%%%%%%%%%%%%%%%%%%%%%%%%%%%%%
\section{Preliminaries and notation}
\label{prelim}

\subsection{Darboux polynomials and integrating factors}

We recall the classical facts we shall use. If the system (\ref{sd2}) has an
elementary first integral then \cite{PrSi} the $1$-form $M\,dx-N\,dy$ has an
integrating factor $R=\prod_i {p_i}^{n_i}$ with $p_i$ irreducible polynomials
and $n_i \in \mathbb{Q}$; if it has a Liouvillian first integral then
\cite{Sin,Chr,Nosjpa2002-2} it has an integrating factor
$R=\exp(A/B)\prod_i{p_i}^{n_i}$, and $B$ and the $p_i$ are Darboux polynomials
of $D$. In both cases the exponents obey
\begin{equation}
\label{pscond}
\sum_i n_i\,q_i + \dv(D) = 0 ,
\end{equation}
where $q_i$ is the cofactor of $p_i$ and $\dv(D) \equiv N_x+M_y$. We shall also
use repeatedly the elementary facts that the product of two Darboux polynomials
is a Darboux polynomial whose cofactor is the sum of the cofactors, and that
every irreducible factor of a Darboux polynomial is itself a Darboux polynomial.

\subsection{Newton polytopes and weights}

For $f=\sum_{(i,j)} c_{ij}\,x^iy^j \in \C[x,y]$, $f \ne 0$, let
$\supp f \equiv \{(i,j) : c_{ij} \ne 0\}$ and let $\New(f) \equiv \conv(\supp f)$
be its {\em Newton polytope}. Given a {\em weight} $w=(w_1,w_2) \in \R^2$ the
{\em $w$-degree} of $f$ is
$$
\nu_w(f) \equiv \max\{\, w_1 i + w_2 j \,:\, (i,j) \in \supp f \,\},
$$
and the {\em $w$-leading part} $f^w$ is the sum of the terms of $f$ attaining
that maximum. A polynomial $f$ is {\em $w$-homogeneous} when $f=f^w$. We stress
that {\em all} $w \in \R^2$ are allowed: weights with negative entries read off
the {\em lowest} degrees, and they carry as much information as the usual ones.
Two standard facts will be used without comment: $\nu_w(fg)=\nu_w(f)+\nu_w(g)$
and $(fg)^w=f^w g^w$, and (Ostrowski) $\New(fg)=\New(f)+\New(g)$, the Minkowski
sum.

For the derivation $D=N\partial_x+M\partial_y$ we set
\begin{equation}
\label{newtonD}
\New(D) \equiv \conv\Big( \big(\supp N - (1,0)\big) \,\cup\, \big(\supp M - (0,1)\big) \Big),
\end{equation}
which is the Newton polytope of $D$ viewed as a derivation (the shifts account
for the differentiations), and, for a weight $w$,
\begin{equation}
\label{rhow}
\rho_w \equiv \max\{\, w_1 i + w_2 j \,:\, (i,j) \in \New(D) \,\}
= \max\big( \nu_w(N)-w_1,\; \nu_w(M)-w_2 \big).
\end{equation}
The {\em $w$-leading derivation} is
\begin{equation}
\label{Dw}
\begin{array}{c}
D^w \equiv A\,\partial_x + B\,\partial_y, \\[1mm]
A = \left\{\begin{array}{ll} N^w & \mbox{if } \nu_w(N)-w_1=\rho_w \\ 0 &
\mbox{otherwise}\end{array}\right. , \qquad
B = \left\{\begin{array}{ll} M^w & \mbox{if } \nu_w(M)-w_2=\rho_w \\ 0 &
\mbox{otherwise}\end{array}\right. .
\end{array}
\end{equation}
By construction $D^w \ne 0$ and $D^w$ is quasi-homogeneous of $w$-degree
$\rho_w$, in the sense that $\nu_w(D^w(f))=\rho_w+\nu_w(f)$ for every
$w$-homogeneous $f$ with $D^w(f) \ne 0$. Finally we write
$E_w \equiv w_1x\,\partial_x + w_2y\,\partial_y$ for the quasi-homogeneous Euler
operator, so that $E_w(f)=\nu_w(f)\,f$ for $w$-homogeneous $f$.

%%%%%%%%%%%%%%%%%%%%%%%%%%%%%%%%%%%%%%%%%%%%%%%%%%%%%%%%%%%%%%%%%%%%%
\section{The Newton bound for the cofactor}
\label{newtonsec}

The first result already removes most of the unknowns. It is not new: it is
Proposition 6 of \cite{ChezeSparse}, proved there in any number of variables. We
state it in the form we shall use and include a short proof of the planar case,
which is independent of the one given there and which we shall need again in
Section \ref{facesec}.

\begin{teor}[Ch\`eze \cite{ChezeSparse}, Proposition 6]
\label{newtonbound}
Let $p$ be a Darboux polynomial of $D$ with cofactor $q$. Then
$$
\New(q) \subseteq \New(D).
$$
In particular $\supp q$ is contained in the set of lattice points of $\New(D)$
with non-negative coordinates.
\end{teor}

\noindent
{\bf Proof:} From $\supp\big(N\,\partial_x f\big) \subseteq
(\supp N - (1,0)) + \supp f$ and likewise for the second term we get
$\New(D(f)) \subseteq \New(D) + \New(f)$ for every $f$, the sum being the
Minkowski sum. Applying this to $f=p$ and using Ostrowski's theorem on the right
hand side of (\ref{dpeq}),
$$
\New(q) + \New(p) = \New(q\,p) = \New(D(p)) \subseteq \New(D) + \New(p).
$$
Since $\New(p)$ is a non-empty compact convex set, Minkowski summands may be
cancelled, and $\New(q) \subseteq \New(D)$ follows. $\,\,\,\Box$

\begin{obs}
Taking $w=(1,1)$ in Theorem \ref{newtonbound} gives $\deg q \le d-1$, the
classical bound. The theorem is therefore a genuine refinement of it, and the
refinement is substantial precisely in the situation which is hardest for the
MUC, namely {\em sparse} vector fields of high degree. The proof above differs
from the one in \cite{ChezeSparse}, which proceeds through a chain of
inequalities between the $\nu_w$-degrees of the two sides of (\ref{dpeq}); the
Minkowski cancellation used here seems to us to show more directly why
$\New(p)$ drops out of the conclusion.
\end{obs}

\begin{cor}
\label{divinside}
$\New(\dv(D)) \subseteq \New(D)$.
\end{cor}

\noindent
{\bf Proof:} $\supp(N_x) \subseteq \supp N - (1,0)$ and
$\supp(M_y) \subseteq \supp M - (0,1)$. $\,\,\,\Box$

\medskip

Corollary \ref{divinside} explains an empirical observation made in
\cite{Nosjde2021}: there we noticed that the monomials of the cofactor $Q_0$ of
the product $\prod_i p_i$ tend to be among the monomials of
$T_0 \equiv \dv(D_0)$, and used this as a heuristic to build cheaper candidates.
Theorem \ref{newtonbound} and Corollary \ref{divinside} show that both supports
live inside the same polytope $\New(D_0)$. When moreover
$\New(\dv(D_0))=\conv S$ -- which is the case for dense fields, but not for most
of the benchmarks below, whose polytopes have vertices with a negative
coordinate -- every lattice point of $S$ lies in $\New(\dv(D_0))$, so that
$\supp Q_0 \subseteq \New(\dv(D_0))$: the heuristic is then a theorem at the
level of Newton polytopes.

\medskip

The reduction achieved is best appreciated numerically. Table \ref{tabnewton}
lists, for the vector fields used as benchmarks in \cite{Nosjde2021}, the
dimension $d(d+1)/2$ of the space of {\em a priori} candidates for $q$ and the
number $|S|$ of lattice points of $\New(D)$, i.e. the number of unknowns that
actually survive.

\begin{table}[h]
{\begin{center} {\footnotesize
\begin{tabular}{|c|c|c|c|c|}
\hline
Example & $d$ & $\dim \C[x,y]_{\le d-1}$ & $|S|$ & reduction \\
\hline
Sec. 2.3 of \cite{Nosjde2021} & 7 & 28 & 10 & $64\%$ \\
\hline
1 & 7 & 28 & 16 & $43\%$ \\
\hline
3 & 17 & 153 & 37 & $76\%$ \\
\hline
5 & 15 & 120 & 13 & $89\%$ \\
\hline
7 & 6 & 21 & 3 & $86\%$ \\
\hline
8 & 6 & 21 & 12 & $43\%$ \\
\hline
9 & 16 & 136 & 49 & $64\%$ \\
\hline
10 & 2 & 3 & 2 & $33\%$ \\
\hline
11 & 4 & 10 & 10 & $0\%$ \\
\hline
\end{tabular} }
\end{center}}
\caption{\footnotesize The Newton bound of Theorem \ref{newtonbound} on the
benchmark vector fields of \cite{Nosjde2021}; $\dim \C[x,y]_{\le d-1}=d(d+1)/2$
and $|S| = \#(\New(D)\cap\Z^2_{\ge0})$. In every case the cofactors of all
the known Darboux polynomials were verified to be supported in $\New(D)$. Note
that the only example for which the bound is vacuous is number 11, which is
precisely the example lying outside the scope of the algorithms of
\cite{Nosjde2021}. The column $|S|$ is the quantity denoted $B$ in
\cite{ChezeSparse}, so the table also records, for these fields, the sparse
Darboux and Jouanolou bounds $B+1$ and $B+2$ of that reference.}
\label{tabnewton}
\end{table}

%%%%%%%%%%%%%%%%%%%%%%%%%%%%%%%%%%%%%%%%%%%%%%%%%%%%%%%%%%%%%%%%%%%%%
\section{The face equations}
\label{facesec}

Theorem \ref{newtonbound} bounds the {\em support} of $q$. We now show that the
{\em coefficients} of $q$ on the boundary of that polytope are not free either:
on every face they are determined, up to a finite choice, by an explicit
quasi-homogeneous computation.

\begin{teor}
\label{facedic}
Let $p$ be a Darboux polynomial of $D$ with cofactor $q$, and let $w \in \R^2$.
Then exactly one of the following holds:

\vspace{2mm}
\noindent
$(i)$ $D^w(p^w) \ne 0$, and then $\nu_w(q)=\rho_w$ and
$$
D^w(p^w) = q^w\,p^w ;
$$

\vspace{2mm}
\noindent
$(ii)$ $D^w(p^w) = 0$, and then $\nu_w(q) < \rho_w$.

\noindent
Here $\nu_w(0)=-\infty$, so that $q=0$ -- a polynomial first integral -- falls
under $(ii)$.
\end{teor}

\noindent
{\bf Proof:} If $q=0$ then $D(p)=0$, whose $w$-leading part gives
$D^w(p^w)=0$, and $(ii)$ holds; assume $q \ne 0$. Write $p = p^w + \tilde p$ with $\nu_w(\tilde p) < \nu_w(p)$, and
similarly $q=q^w+\tilde q$. Decomposing $D=D^w+\tilde D$, where
$\nu_w(\tilde D(f)) < \rho_w + \nu_w(f)$, the terms of $D(p)$ of $w$-degree
$\rho_w+\nu_w(p)$ are exactly those of $D^w(p^w)$, while the terms of $q\,p$ of
$w$-degree $\nu_w(q)+\nu_w(p)$ are exactly those of $q^w p^w \ne 0$. Hence
$\nu_w(D(p)) \le \rho_w+\nu_w(p)$, with equality if and only if
$D^w(p^w) \ne 0$. Since $\nu_w(D(p))=\nu_w(q\,p)=\nu_w(q)+\nu_w(p)$, we obtain
$\nu_w(q) \le \rho_w$ with equality if and only if $D^w(p^w) \ne 0$; and in that
case comparing the leading parts gives $D^w(p^w)=q^wp^w$. $\,\,\,\Box$

\medskip

\begin{obs}
Theorem \ref{facedic} contains Theorem \ref{newtonbound}: $\nu_w(q) \le \rho_w$
for every $w$ is precisely $\New(q) \subseteq \New(D)$. We have stated the two
separately because the Newton bound is unconditional and cheap, whereas the face
equations involve the dichotomy and therefore a branching.
\end{obs}

The point of Theorem \ref{facedic} is that alternative $(i)$ is a
{\em quasi-homogeneous} Darboux problem in two variables, and such problems are
completely solvable in closed form. Define
\begin{equation}
\label{deltaw}
\Delta_w \equiv w_1\,x\,B - w_2\,y\,A ,
\end{equation}
where $A,B$ are the components (\ref{Dw}) of $D^w$; $\Delta_w$ is the
``determinant'' of the pair $(E_w,D^w)$ and is $w$-homogeneous.

\begin{teor}
\label{facestruct}
Assume alternative $(i)$ of Theorem \ref{facedic}, i.e. $D^w(p^w)=q^wp^w \ne 0$.

\vspace{2mm}
\noindent
$(a)$ If $\Delta_w \not\equiv 0$, then every irreducible factor of $p^w$ divides
$\Delta_w$. Consequently $p^w$ is, up to a constant, a product of powers of the
irreducible factors of $\Delta_w$, and $q^w = D^w(p^w)/p^w$.

\vspace{2mm}
\noindent
$(b)$ If $\Delta_w \equiv 0$, then either $D^w = h\,E_w$ for a polynomial $h$,
in which case
$$
q^w = \nu_w(p)\; h ,
$$
or no such polynomial $h$ exists and alternative $(i)$ is impossible.
\end{teor}

\noindent
{\bf Proof:} $(a)$ Let $\ell$ be an irreducible factor of $p^w$. Since $p^w$ is
$w$-homogeneous so is $\ell$, hence $E_w(\ell)=\nu_w(\ell)\,\ell$ and the curve
$\ell=0$ is invariant under $E_w$. Being a factor of the Darboux polynomial
$p^w$ of $D^w$, $\ell$ is itself a Darboux polynomial of $D^w$, so $\ell=0$ is
invariant under $D^w$ as well. At a smooth point of $\ell=0$ the tangent line is
one dimensional, so the two vector fields are parallel there and the determinant
$\Delta_w$ of the pair vanishes on $\ell=0$; as $\ell$ is irreducible,
$\ell \mid \Delta_w$.

\noindent
$(b)$ Suppose first $w_1w_2 \ne 0$. Then $\Delta_w \equiv 0$ means
$A/(w_1x)=B/(w_2y)=:h$ as rational functions, so that $D^w = h\,E_w$ and, for
$w$-homogeneous $P$, $D^w(P)=h\,E_w(P)=\nu_w(P)\,h\,P$. Taking $P=p^w$ gives
$q^w=\nu_w(p)\,h$, which forces $h$ to be a polynomial because $q^w$ is.
If $w_1=0$ (the case $w_2=0$ is symmetric), $\Delta_w=-w_2\,y\,A \equiv 0$ gives
$A=0$ and $D^w=B\,\partial_y$; a $w$-homogeneous $P$ has the form
$P=g(x)\,y^{\nu}$ with $\nu=\nu_w(P)/w_2$, so $y\,P_y=\nu_w(P)\,P/w_2$ and
$D^w(P)=\nu_w(P)\,(B/(w_2y))\,P$, and again $h=B/(w_2y)$ must be a polynomial.
$\,\,\,\Box$

\begin{obs}
\label{faceprior}
Leading-part arguments of this kind -- restricting $D(p)=q\,p$ to a
quasi-homogeneous component, or to the terms dominant along a branch -- are
standard in the study of invariant algebraic curves: they underlie the Puiseux
series approach of M.V. Demina \cite{Dem}, the balances of J. Llibre and
C. Valls \cite{LlVa}, the necessary conditions of \cite{ChGiGr}, and the
birational normalisations of A. Ferragut and A. Gasull \cite{FeGa}. Theorems
\ref{facedic} and \ref{facestruct} are an elementary instance, stated in the
form we need. Their contribution to the present paper is the way they are used:
one weight per edge of $\New(D)$, each branch fixing simultaneously the boundary
coefficients of $q$ and a face of $\New(p)$, and the resulting finite lists
combined by the compatibility test of Section \ref{algsec}.
\end{obs}

\begin{cor}
\label{facefinite}
For each weight $w$ and each degree bound $n$ on $p$, the set of possible pairs
$(p^w,q^w)$ is finite and explicitly computable: in case $(a)$ one runs over the
exponent vectors $e$ with $\sum_i e_i \deg(g_i) \le n$, where $g_i$ are the
irreducible factors of $\Delta_w$, and keeps those $P=\prod_i g_i^{e_i}$ for
which $D^w(P)/P$ is a polynomial; in case $(b)$ one runs over the finitely many
attainable values of $\nu_w(p)$.
\end{cor}

\begin{obs}
\label{whatisfixed}
Fixing a branch at the weight $w$ prescribes two different things at once:
\begin{itemize}
\item the coefficients of $q$ at the lattice points of the face
$\{\,m \in \New(D) : \langle w,m\rangle = \rho_w\,\}$, and
\item the face $\{\,m : \langle w,m\rangle = \nu_w(p)\,\}$ of $\New(p)$ together
with the coefficients of $p$ there (up to one global scalar), plus the vanishing
of all coefficients of $p$ above that face.
\end{itemize}
Running over all the edge normals of $\New(D)$ therefore prescribes the whole
{\em boundary} of the cofactor: only the interior lattice points of $\New(D)$
are left free. On the $p$ side the effect is even stronger, since the
constraints of different weights combine, and in practice the space in which $p$
is sought collapses to a handful of dimensions.
\end{obs}

\begin{exem}
\label{ex1}
Consider the vector field of Section 2.3 of \cite{Nosjde2021}:
$$
N = 2xy^6-7x^2y^3+2x^3+3xy, \qquad M = -y^7+xy^4-x^2y+y^2 .
$$
Here $d=7$, $\dv(D)=5\,(x^2-2xy^3-y^6+y)$ and
$\New(D)=\conv\{(0,1),(0,6),(2,0)\}$, whose lattice points are the ten monomials
$$
S=\{\,y,\,y^2,\,y^3,\,y^4,\,y^5,\,y^6,\,xy,\,xy^2,\,xy^3,\,x^2\,\}
$$
instead of the $28$ monomials of degree $\le 6$. The edge normals of $\New(D)$
are $w=(3,1)$, $w=(-1,0)$ and $w=(-1,-2)$; adding the three standard weights
$(1,1)$, $(1,0)$ and $(0,1)$ one obtains the six weights actually used by the
algorithm. For $w=(3,1)$ one finds $\rho_w=6$,
$$
D^w = (2xy^6-7x^2y^3+2x^3)\,\partial_x + (-y^7+xy^4-x^2y)\,\partial_y ,
$$
$\Delta_w=-5\,xy\,(x-y^3)^2$, and the branch
corresponding to $P^w=x-y^3$ returns $q^w=2x^2-2xy^3-3y^6$: three of the four
monomials of the cofactor of the Darboux polynomial $x-y^3$ are read off at
once. For $w=(1,1)$ the leading forms are $N_7=2xy^6$, $M_7=-y^7$, so
$D^{(1,1)}=y^6(2x\partial_x-y\partial_y)$ and $\Delta_{(1,1)}=-3xy^7$. Case
$(a)$ of Theorem \ref{facestruct} applies: the leading form of $p$ is a monomial
$x^ay^b$, and then $D^{(1,1)}(x^ay^b)=(2a-b)\,y^6\,x^ay^b$, so the degree-$6$
part of the cofactor must be $(2a-b)\,y^6$. For the Darboux
polynomial $y(x-y^3)(xy^2-1)$ of \cite{Nosjde2021}, whose leading form is
$-xy^6$, this gives $(2 \cdot 1 - 6)y^6 = -4y^6$, which is indeed the
degree-$6$ part of its cofactor $x^2-6xy^3-4y^6+4y$.
\end{exem}

%%%%%%%%%%%%%%%%%%%%%%%%%%%%%%%%%%%%%%%%%%%%%%%%%%%%%%%%%%%%%%%%%%%%%
\section{The spectrum at the finite singular points}
\label{specsec}

The faces of $\New(D)$ govern the boundary of the cofactor. The interior is
governed by the finite singular points.

\begin{teor}
\label{spectral}
Let $s$ be a singular point of $D$, i.e. $N(s)=M(s)=0$, and let
$\lambda_1,\lambda_2$ be the eigenvalues of the Jacobian matrix of $(N,M)$ at
$s$. Let $p$ be a Darboux polynomial of $D$ with cofactor $q$, and let
$m \equiv \ord_s(p)$ be the order of vanishing of $p$ at $s$. Then
$$
q(s) = k_1\,\lambda_1 + k_2\,\lambda_2 \qquad
\mbox{for some } k_1,k_2 \in \Z_{\ge 0} \mbox{ with } k_1+k_2 = m .
$$
\end{teor}

\noindent
{\bf Proof:} Translate $s$ to the origin. Write $N=N_1+N_{\ge2}$ and
$M=M_1+M_{\ge2}$, where $N_1,M_1$ are the linear parts, and put
$L \equiv N_1\,\partial_x + M_1\,\partial_y$. Expanding $p=p_m+p_{\ge m+1}$ into
homogeneous components with $p_m \ne 0$, and $q=q(0)+q_{\ge1}$, the homogeneous
component of degree $m$ of $D(p)$ is $L(p_m)$ while that of $q\,p$ is
$q(0)\,p_m$. Hence
$$
L(p_m) = q(0)\,p_m ,
$$
that is, $q(0)$ is an eigenvalue of the linear operator induced by $L$ on the
space $H_m$ of homogeneous polynomials of degree $m$. Choosing coordinates in
which the Jacobian $J$ is upper triangular, $L$ acts triangularly on the
monomial basis of $H_m$ with diagonal entries $k_1\lambda_1+k_2\lambda_2$,
$k_1+k_2=m$, $k_i \ge 0$; these are therefore its eigenvalues. (If $L=0$ then
$\lambda_1=\lambda_2=0$ and the above forces $q(0)=0$, which is again of the
stated form.) $\,\,\,\Box$

\begin{cor}
\label{spec0}
If $p(s) \ne 0$ then $q(s)=0$. Moreover $\dv(D)(s)=\lambda_1+\lambda_2$ for
every singular point $s$.
\end{cor}

\begin{obs}
Theorem \ref{spectral} is essentially classical. J. Chavarriga, H. Giacomini
and M. Grau \cite{ChGiGr} proved that $q(s)=0$ when $p(s)\ne 0$ (their Lemma 10)
and, for a non-degenerate or elementary degenerate singular point with
eigenvalues $\lambda\ne\mu$, $\lambda\ne0$, that the lowest-order part of $p$
at $s$ factors as $\ell_\lambda^{\,r}\ell_\mu^{\,m-r}$ along the eigendirections
and that $q(s)=r\mu+(m-r)\lambda$ (their Theorem 13). This is the
multiplicity-graded statement above, together with the identification of $k_1,
k_2$ through the tangent cone, under those hypotheses. The argument given here,
through the triangular action of the linear part on $H_m$, removes the
hypotheses -- equal eigenvalues, a nilpotent or vanishing linear part are all
allowed -- at the price of not identifying which pair $(k_1,k_2)$ occurs, which
is all the algorithm needs. Their use of the result is as an
{\em obstruction}, to prove {\em non}-existence of invariant algebraic curves;
the same discreteness phenomenon appears, in a projective guise, in recent work
of H.-C. Graf von Bothmer \cite{vB}, and in a quasi-homogeneous guise (with
Kovalevskaya exponents) in J. Llibre and C. Valls \cite{LlVa}. The underlying
mechanism -- the lowest-order part of $p$ at a stationary point is an
eigenvector of the action of the linear part on homogeneous forms -- is the one
used by S. Walcher \cite{Wal} and by C. Christopher, J. Llibre, C. Pantazi and
X. Zhang \cite{ChLlPaZh} in their work on the Poincar\'e problem, and we make no
claim of novelty for it. What matters for the present purpose is its use as a
{\em constructive} step, at every finite singular point at once.
\end{obs}

\begin{cor}
\label{overdet}
Let $s_1,\dots,s_\mu$ be the distinct finite singular points of $D$, let
$p$ be a Darboux polynomial with $\deg p \le n$, and suppose its cofactor is
known to lie in an affine space
$q = q_0 + \sum_{t=1}^{k} a_t\,b_t$, with $q_0$ fixed and $b_1,\dots,b_k$
fixed monomials (for instance $q_0=0$ and $\{b_t\}=S$, or the data left by a face
family in Section \ref{algsec}). Let $B$ be the $\mu \times k$ matrix
$B_{jt}=b_t(s_j)$. If $\mathrm{rank}\,B = k$, then $q$ is determined by the
vector $(q(s_1),\dots,q(s_\mu))$, and the admissible such vectors form a finite
set. In particular $\mu \ge k$ is necessary for the finite spectrum alone to
determine $q$.
\end{cor}

\noindent
{\bf Proof:} The map $a \mapsto (q(s_j))_j = (q_0(s_j))_j + B\,a$ is injective
when $\mathrm{rank}\,B=k$. By Theorem \ref{spectral} each $q(s_j)$ ranges over
the finite set $\{k_1\lambda_1^{(j)}+k_2\lambda_2^{(j)} : k_1+k_2 \le n\}$,
since $\ord_{s_j}(p) \le \deg p \le n$. $\,\,\,\Box$

\begin{obs}
\label{adapted}
Corollary \ref{spec0} also explains an empirical observation reported in
\cite{Nosjde2021} and left unexplained there. In that method one solves a linear
system whose solution set is an affine family
$P = P_0 + \sum_{j=1}^{k} a_j\,C_j$, and it was observed that, on collecting the
solution with respect to the surviving indeterminates $a_j$ and factoring the
coefficients $C_j$, the sought polynomial {\em sometimes} appeared as a factor
of one of them -- and sometimes did not, depending on how the system had been
solved. The dichotomy is exactly the following.

For a {\em fixed} $p$, divisibility by $p$ is a {\em linear} condition, so
$$
K_p \;=\; \{\,C \in K \;:\; p \mid C\,\}, \qquad K = \langle C_1,\dots,C_k\rangle ,
$$
is a subspace of $K$ and a basis adapted to it always exists: when the solver's
pivoting happens to produce one, the answer is visible. But the condition
``$C$ is divisible by {\em something}'' is not linear -- it is a determinantal
locus in $\mathbb{P}(K)$, of positive codimension -- so a basis produced without
reference to $D$ misses it with probability one. There is therefore no ordering
of the unknowns that works for all inputs.

What is canonical is a two-step filtration. First the {\em fixed part}
$F=\gcd(P_0,C_1,\dots,C_k)$, which divides every member of the family whatever
the parametrisation and is obtained by one gcd; this is the part that always
appeared. Second, for the {\em moving} part, Corollary \ref{spec0} suggests a
distinguished member. On the projective closure an invariant curve of the
foliation carries singular points of the foliation, generically several, but
they may all lie at infinity: example 7 of Section \ref{exsec} has no finite
singular point at all, and yet $x=0$ is invariant. There is therefore no
theorem that an invariant algebraic curve meets the finite singular set. What
we observe is that on every benchmark field with $\mu>0$ every Darboux
polynomial returned vanishes at at least one finite singular point, whereas a
generic member of $K$ vanishes at none. This suggests the heuristic

\begin{quote}
{\em the sought member of $K$ is the one whose vector of values at the finite
singular points of $D$ is the sparsest},
\end{quote}
and the basis in which the answer ``jumps out'' is the echelon basis adapted to
the flag $K \supseteq K_{s_{i_1}} \supseteq K_{s_{i_1}s_{i_2}} \supseteq \cdots$,
where $K_T=\{C \in K : C|_T = 0\}$, each step being one linear condition. In
practice it suffices to order the unknowns so that the monomials of the Newton
polytope predicted by Theorems \ref{facedic} and \ref{facestruct} are pivoted
last.

As an illustration, take the vector field of Example \ref{ex1}, whose Darboux
polynomials multiply to $p=y(x-y^3)(xy^2-1)$, and a four-dimensional linear
system $K=\langle p,g_1,g_2,g_3\rangle \subset \C[x,y]_{\le 7}$ with $g_1,g_2,g_3$
of degree $7$ and generic coefficients, presented in a generic basis. Then
$\gcd(K)=1$ and no member of that basis vanishes at any of the $11$ finite
singular points: nothing is visible. The polynomial $p$, however, vanishes at
$6$ of them; recovering the sparsest member -- a search over the
$\binom{11}{3}=165$ ways of imposing three vanishing conditions, each of which
cuts $K$ down to a line -- returns $p$ itself. The device {\bf (C2)} of Section
\ref{closing} is the polynomial-time alternative to that search.
\end{obs}

\begin{obs}
For a {\em generic} vector field of degree $d$ one has $\mu=d^2$ by B\'ezout,
while $|S| \le d(d+1)/2$; since $d^2 > d(d+1)/2$ for $d>1$, the finite spectrum
generically over-determines the cofactor. The benchmark fields of
\cite{Nosjde2021} are however very far from generic -- they are sparse, with few
singular points -- and there the faces do most of the work while the spectrum
finishes off the interior coefficients. The two mechanisms are complementary,
which is why the algorithm of the next section uses both.
\end{obs}

\begin{obs}
Theorem \ref{spectral} also yields a useful bound for the enumeration. If $p$ is
irreducible of degree $n$ it cannot divide both $M$ and $N$, say $p \nmid N$;
B\'ezout applied to $p$ and $N$ then gives
$\sum_s \ord_s(p) \le \sum_s \ord_s(p)\,\ord_s(N) \le n\,d$, so the total
``budget'' of the integers $k_1+k_2$ over all singular points is at most $n\,d$.
\end{obs}

%%%%%%%%%%%%%%%%%%%%%%%%%%%%%%%%%%%%%%%%%%%%%%%%%%%%%%%%%%%%%%%%%%%%%
\section{The algorithm}
\label{algsec}

\subsection{The basic observation}

Everything rests on the following elementary observation, which is the reason
the previous three sections are useful.

\begin{obs}
\label{linearobs}
For a {\em fixed} $q$, the set $\{\,p \in \C[x,y] : \deg p \le n,\; D(p)=q\,p\,\}$
is a $\C$-vector space, computed by solving a homogeneous {\em linear} system in
the coefficients of $p$.
\end{obs}

Thus the whole difficulty of (\ref{dpeq}) is concentrated in the cofactor, and
Sections \ref{newtonsec}--\ref{specsec} say that the cofactor is a discrete
datum. This suggests the following scheme.

\subsection{The $SCoPe$ semi algorithm}

\begin{algor}[$SCoPe$]$\!$: {\em Singularity-based COfactor PrEscription.}
\label{scopealg}
\
\vspace{3mm}

{\bf Input:} $M,N$ coprime, a degree bound $n$ for $p$.

{\bf Steps:}
\begin{enumerate}

\item Compute $\New(D)$ by (\ref{newtonD}) and let $S \equiv \New(D)\cap\Z^2_{\ge0}$
be the monomial support of the cofactor (Theorem \ref{newtonbound}).

\item Compute the set $W$ of outer normals of the edges of $\New(D)$, together
with $(1,1)$, $(1,0)$ and $(0,1)$.

\item For every $w \in W$ compute $D^w$, $\rho_w$ and $\Delta_w$, and build the
finite list of alternatives of Theorem \ref{facedic}: the branches of case $(i)$
given by Corollary \ref{facefinite}, plus the single branch of case $(ii)$.

\item Traverse the product of these lists, discarding a combination as soon as
two weights prescribe incompatible values for the same coefficient of $q$. Each
surviving combination -- a {\em face family} -- carries
\begin{itemize}
\item the values of $q$ at the boundary lattice points of $\New(D)$, leaving
free only the interior ones, say $k$ of them;
\item a linear subspace $V \subseteq \C[x,y]_{\le n}$, of dimension $N'$,
containing every $p$ compatible with the prescribed faces (Remark
\ref{whatisfixed}).
\end{itemize}

\item If $k=0$: the cofactor is completely prescribed; solve the linear system
of Remark \ref{linearobs} inside $V$ and stop.

\item If $k>0$: close the branch by any of the five devices of Section
\ref{closing} below.

\item Collect the irreducible factors of the polynomials found; each is a Darboux
polynomial of $D$. If none is found, increase $n$ and return to step 3.

\end{enumerate}
\end{algor}

\begin{obs}
As with the algorithms of \cite{Nosjde2021,LPS}, $SCoPe$ is a {\em semi}
algorithm: there is no a priori bound on the degree of the Darboux polynomials
of a given vector field, so step 7 may loop forever. What is new is that each
pass through the loop is a finite enumeration of much smaller problems --
linear when $k=0$, and in general linear, or bilinear in few unknowns, inside
the reduced space $V$ -- rather than a single large quadratic one. Two
propositions make that precise: for fixed $n$ the enumeration is bounded a
priori in terms of $d$ and $n$ alone, so every pass terminates (Proposition
\ref{bound}), and it misses nothing provided the closing step is carried out
exactly (Proposition \ref{complete}, after the closing devices have been
described).
\end{obs}

\begin{prop}
\label{bound}
Let $d=\max(\deg M,\deg N)$, let $n$ be the input degree bound, let $W$ be
the set of weights of step 2 and, for $w \in W$, let ${\cal B}_w$ be the set of
branches built in step 3. Then

\vspace{1mm}
\noindent
$(i)$ $\deg \Delta_w \le d+1$ for every $w$; consequently $\Delta_w$ has at most
$d+1$ distinct irreducible factors and
$$
|{\cal B}_w| \;\le\; \binom{n+d+1}{d+1} + \binom{n+2}{2} ;
$$

\vspace{1mm}
\noindent
$(ii)$ $|W| \le e+3$, where $e$ is the number of edges of $\New(D)$, and
$e=O(d^{2/3})$;

\vspace{1mm}
\noindent
$(iii)$ hence the traversal of step 4 visits at most $\prod_{w\in W}|{\cal B}_w|$
nodes, a quantity depending only on $(d,n)$ -- and, as a cost estimate,
astronomically pessimistic (see the remark below); each node costs at most
$|S| \le d(d+1)/2$ coefficient comparisons, and each surviving family one linear
solve in at most $\binom{n+2}{2}$ unknowns.

In particular steps 1--6 always terminate, and the word ``semi'' refers only to
the absence of an a priori bound for $n$, that is, to the Poincar\'e problem.
\end{prop}

\noindent
{\bf Proof:} $(i)$ Writing $D^w=A\,\partial_x+B\,\partial_y$ one has
$A=N^w$ and $B=M^w$, both of degree $\le d$, so
$\Delta_w=w_1xB-w_2yA$ has degree $\le d+1$ and therefore at most $d+1$
pairwise non-associate irreducible factors $g_1,\dots,g_\ell$. In case $(i)$ of
Theorem \ref{facedic} the candidates for $p^w$ are, by Corollary
\ref{facefinite}, the products $\prod_i g_i^{e_i}$ with
$\sum_i e_i \deg g_i \le n$; since $\deg g_i \ge 1$ their number is at most
$\#\{e \in \Z_{\ge0}^{\ell} : \sum_i e_i \le n\} = \binom{n+\ell}{\ell}
\le \binom{n+d+1}{d+1}$.
In case $(b)$ of Theorem \ref{facestruct} the branches are indexed by the
attainable values of
$\nu_w(p)=\max\{\langle w,m\rangle : m \in \supp p\}$, of which there are at most
the number $\binom{n+2}{2}$ of monomials of degree $\le n$. Cases $(a)$ and $(b)$
are exclusive, and alternative $(ii)$ of Theorem \ref{facedic} adds a single
branch, so $|{\cal B}_w| \le \max\big(\binom{n+d+1}{d+1},\binom{n+2}{2}\big)+1$,
which is at most the stated sum.

$(ii)$ The points defining $\New(D)$ are $(i-1,j)$ with $i+j \le \deg N$ and
$(i,j-1)$ with $i+j \le \deg M$, so $\New(D)$ is a lattice polygon contained in
the box $[-1,d]^2$, of side $d+1$; and a convex lattice polygon contained in a
box of side $L$ has $O(L^{2/3})$ vertices, hence as many edges, by the classical
estimate of Jarn\'ik \cite{Jar} and Andrews \cite{And}. The remaining weights are
the three standard ones.

$(iii)$ Immediate. $\,\,\,\Box$

\begin{obs}
The bound of Proposition \ref{bound} is enormously pessimistic, and deliberately
so: it is there to certify termination, not to predict cost. What governs the
actual cost is the compatibility test of step 4, which is extremely effective
because different weights prescribe overlapping sets of coefficients of $q$. On
the vector field of Example \ref{ex1} the six weights carry $13$, $20$, $9$, $9$,
$9$ and $11$ branches, so the product is $2\,084\,940$; the traversal visits
$212$ nodes and $13$ families survive. Across the nine benchmarks of Section
\ref{exsec} the surviving families number between $2$ and $1235$, while the
formal products run into the millions.
\end{obs}

\subsection{Closing a branch}
\label{closing}

When $k>0$ interior coefficients of $q$ are left free, we write
$q = q_0 + \sum_{t=1}^{k} a_t\,b_t$, the $b_t$ being the interior monomials, and
$p=\sum_{i=1}^{N'} v_i\,P_i$ with $\{P_i\}$ a basis of $V$. Five devices are
available, and they can be used in parallel, since each of them fails on
branches that the others handle.

\medskip
\noindent
{\bf (C1) The finite spectrum.} Enumerate, for each singular point $s_j$, the
admissible values of $q(s_j)$ given by Theorem \ref{spectral}, and keep the
assignments for which the resulting interpolation problem for $(a_1,\dots,a_k)$
is consistent. As soon as $k$ independent conditions are collected the cofactor
is determined and step 5 applies. This is the cheapest device whenever $k$ is
small, which is the typical situation after step 4; the implementation uses it
for $k \le 6$ ({\tt specbudget}) and caps the number of search nodes
({\tt specnodes}, default $60\,000$).

\medskip
\noindent
{\bf (C2) The extactic curve of the reduced space.} By Pereira's theorem
\cite{Per} every Darboux polynomial lying in a vector space $V$ divides the
extactic curve
$$
E_V(D) = \det \big[\, D^{\,i-1}(P_j) \,\big]_{i,j=1}^{N'} .
$$
The classical use of this identity takes for $V$ the whole space of polynomials
of degree $\le n$, whose dimension $(n+1)(n+2)/2$ makes the determinant
prohibitive. Here $V$ is the {\em reduced} space produced by the face stage, and
$N'$ is typically $1$, $2$ or $3$; the determinant is then immediate, and
factoring it yields all the Darboux polynomials of the branch at once, with no
reference to $q$ (if $E_V(D) \equiv 0$ the field has a rational first integral
\cite{Per}, and the device gives no information on the branch). The
implementation applies {\bf (C2)} only when $N'$ does not exceed a threshold
({\tt extcap}, default $4$); larger reduced spaces are often still affordable,
as example 3 shows (Section \ref{failsec}).

\medskip
\noindent
{\bf (C3) Linearisation by lifting.} The system $D(p)=q\,p$ is quadratic only
through the products $a_t v_i$. Setting $z_{t,i} \equiv a_t v_i$ turns it into a
{\em linear} homogeneous system in the $N'+kN'$ unknowns $(v,z)$; the solutions
of the original problem are the points of its kernel at which the $k \times N'$
matrix $Z=(z_{t,i})$ has rank one, $Z=a\,v^{\rm T}$. When $k$ is large the
kernel need not be small -- the lifted system may have far fewer independent
equations than unknowns -- but only its projection onto the $v$-coordinates
matters, since every solution $p$ lies in it, and that projection can be very
small: on example 9 the correct family gives $80$ equations in $180$ unknowns,
a kernel of dimension $101$, and a projection onto $v$ of dimension $2$,
spanned by the sought polynomial and $x^2y^2$ (Section \ref{c5sec}). The
rank-one condition then has to be tested on a handful of candidates only. The
current implementation does not project: it computes the kernel and gives up
when its dimension exceeds a threshold ({\tt maxpar}, default $8$).

\medskip
\noindent
{\bf (C4) The reduced bilinear system.} As a last resort, $D(p)=q\,p$ is solved
directly in the reduced unknowns $(v,a)$ left by the face stage. It is bilinear,
but small -- typically a couple of dozen unknowns -- and a general-purpose
solver disposes of it. This is the only device whose cost is not polynomial, and
in the implementation it is fired only when the other devices have all failed on
the branch and $N'+k$ does not exceed a threshold ({\tt bilincap}, default
$24$).

\medskip
\noindent
{\bf (C5) Consensus.} This is the device that removes the depth barrier of
{\bf (C1)}, and it comes from reading Corollary \ref{spec0} in the right
direction. That corollary says that $q(s)=0$ at {\em every} singular point off
the curve. Writing $c_j = q_0(s_j)$ and $B_{jt}=b_t(s_j)$, the conditions
$q(s_j)=0$ read
$$
c + B\,a = 0 ,
$$
an overdetermined linear system in the $k$ unknowns $a$ which can fail only at
the singular points lying on $\{p=0\}$, and fails exactly at those where
$q(s_j)\ne 0$; it may still hold at some of the points on the curve (it does at
all of them for $x-y^3$ in Example \ref{ex1}). The number of failing rows is at
most the number of singular points on the curve, hence at most $n\,d$ by the
B\'ezout bound of Section \ref{specsec}. That the failing rows are a
{\em minority} of $\mu$ is not guaranteed a priori, and it is the hypothesis
under which this device works best. On the benchmarks of Section \ref{exsec}
it holds for every Darboux polynomial returned on the fields having more than
ten finite singular points, the largest proportion of failing rows being
$7$ of $15$ (for $y^4-4xy-3$ in example 5); note that the proportion of singular
points lying on the curve can be larger ($8$ of $15$ for $y^6-3x$ in the same
example, whose cofactor nevertheless vanishes at all $15$). Determining $a$ is
therefore not a search over the $(k_1^{(j)},k_2^{(j)})$ but a {\em robust
regression}: find the $a$ for which $c+Ba$ vanishes on as many rows as
possible. We solve it by $50$ passes of iteratively reweighted least squares for
the $\ell^1$ criterion, on the row- and column-equilibrated system; take as
consensus set the rows whose residual is at most ten times the median residual;
refit by least squares on it; recompute the consensus set with a tight
tolerance and refit once more; and reconstruct $a$ over $\Q$. The proposal is
discarded if a consensus set has fewer than $k$ rows, if the final residual on
it exceeds $10^{-9}$, or if the coefficients cannot be rationalised. Since any
$k$ rows on which $B$ has full rank can be fitted exactly, the size of the
consensus set alone does not reject a family; what rejects the wrong families
is the rationalisation and, decisively, the next step: the proposed $q$ is used
to solve the {\em linear} problem $D(p)=q\,p$, and the family counts as closed
only if that solve returns a nonconstant $p$, certified symbolically. The device
therefore cannot produce a false positive, and it is polynomial in $\mu$ and
$k$; no enumeration of the spectral data occurs at any point.

By Corollary \ref{overdet}, {\bf (C5)} -- like any closing device that uses only
the finite spectrum -- can determine $q$ only when $\mathrm{rank}\,B=k$, in
particular when $\mu \ge k$. The implementation does not attempt {\bf (C5)} on a
branch with $\mu<k$; the other devices may still close it (Section
\ref{failsec}).

\subsection{$LPS$ as a particular case}

\begin{prop}
\label{lpsthm}
Prescribing $q=\dv(D)$ in Remark \ref{linearobs} yields exactly the polynomial
inverse integrating factors of $D$, i.e. the polynomial form of the $LPS$ method
of \cite{LPS}.
\end{prop}

\noindent
{\bf Proof:} $V$ is an inverse integrating factor of $D$ if and only if
$D(V)=V\,\dv(D)$. In the formulation of \cite{LPS} one introduces
$\tilde{D} \equiv D - z\,\dv(D)\,\partial_z$ and solves the linear problem
$\tilde{D}(zV)=0$; expanding, $\tilde{D}(zV)=z\,(D(V)-\dv(D)\,V)$, so the two
conditions coincide. $\,\,\,\Box$

\begin{obs}
This is the natural way to view $LPS$: it is the branch of $SCoPe$ in which the cofactor is guessed to be
$\dv(D)$. That guess is admissible in the sense of Theorem \ref{spectral} -- by
Corollary \ref{spec0} one has $\dv(D)(s)=\lambda_1+\lambda_2$ at every singular
point, which is the value $k_1=k_2=1$ -- and it succeeds exactly when $D$ has a
{\em polynomial} inverse integrating factor. $SCoPe$ replaces the single guess by
the complete finite list of admissible cofactors, and therefore reaches the
Darboux polynomials that are not assembled into a polynomial inverse integrating
factor of the prescribed shape.
\end{obs}

\begin{obs}
\label{lpsvariants}
The other forms of $LPS$ in \cite{LPS} are prescriptions of the same kind, with
a different cofactor. In the rational variant one looks for $V=P/g$ with $g$ a
prescribed Darboux polynomial of cofactor $q_g$ (in \cite{LPS} $g$ is identified
as a greatest common divisor of partial derivatives); then $D(V)=\dv(D)\,V$ is
the linear problem $D(P)=(\dv(D)+q_g)\,P$. In the algebraic variant one looks for
$V$ with $V^k=P$ polynomial, and $D(V)=\dv(D)\,V$ becomes $D(P)=k\,\dv(D)\,P$.
Both cofactors are admissible in the sense of Theorem \ref{spectral}, being sums
of admissible cofactors. In dimension three the same mechanism reappears in the
second-order setting of \cite{LPS}, whose Jacobi-multiplier route rests on
X. Zhang's theorem on Darboux Jacobi multipliers \cite{Zha}: if a rational second-order
equation has two first integrals of the class $L_S$, with $S$-numerators $P_0$,
$P_1$, then the Darboux polynomials $B_k$ of the associated Cartan field
$\mathfrak X$ with the prescribed cofactors $\dv(\mathfrak X)+P_k$ are each
obtained by one linear solve, and $B_0B_1/(P_0-P_1)$ is a rational inverse
Jacobi multiplier \cite{LPS}. This is, as far as we know, the
first instance of prescribing the cofactor in three variables; there the
cofactor is not enumerated but read off from the $S$-functions.
\end{obs}

\subsection{Interaction with the associated vector field of \cite{Nosjde2021}}
\label{assoc}

The method of \cite{Nosjde2021} produces the polynomial
$$
{\cal I} = \frac{M_0N_1-M_1N_0}{\dv(D_0)} ,
$$
where $D_1=N_1\partial_x+M_1\partial_y$ is the associated field, defined by
$D_1(R_0)=0$. In the regular case ${\cal I}=\prod_ip_i$ is the square-free
product of the Darboux polynomials occurring in the integrating factor $R_0$;
being a product of Darboux polynomials of $D_0$, it is itself one, with
cofactor $Q_0=\sum_iq_i$. Hence $SCoPe$ can be applied directly to $D_0$ with
${\cal I}$ as target, searching for the whole product at once instead of the
individual factors; all the results of Sections
\ref{newtonsec}--\ref{specsec} apply verbatim to ${\cal I}$ and $Q_0$. The price
is the degree of the polynomial candidate, which is $\deg{\cal I}$ rather than
$\max_i\deg p_i$, and on the harder benchmarks it is prohibitive: on example 3
the number of coefficients grows by a factor $5.7$. The individual $p_i$ remain
the cheaper target. In either form, $SCoPe$ needs neither $M_1$ nor $N_1$, that
is, it bypasses the computation of the associated field, which in
\cite{Nosjde2021} was itself one of the two costly steps.

The structure of ${\cal I}$, and the two cofactor prescriptions it satisfies
(with respect to $D_1$ and to $D_0$), are studied in a companion note
\cite{Note}, included among the ancillary files of the arXiv version of this paper. We only record the consequence
relevant here: on the benchmarks of Table \ref{tabmain}, $Q_0\ne\dv(D_0)$ in
every field where ${\cal I}$ is a polynomial except example 8, so for those
fields it is the finite enumeration of Sections
\ref{newtonsec}--\ref{specsec}, and not the single guess $q=\dv(D)$, that
reaches ${\cal I}$.

\subsection{Completeness for a fixed degree bound}

\begin{prop}
\label{complete}
Let $p$ be a Darboux polynomial of $D$ with $\deg p \le n$ and cofactor $q$.

\vspace{1mm}
\noindent
$(i)$ At least one face family surviving step 4 of Algorithm \ref{scopealg} is
{\em compatible} with $p$: the coefficients of $q$ it prescribes are those of
the true cofactor, and its reduced space $V$ contains $p$.

\vspace{1mm}
\noindent
$(ii)$ Consequently, if on every surviving family the closing step is carried
out exactly and without size limits -- for instance by computing the complete
solution set of the reduced bilinear system {\bf (C4)} -- then every irreducible
factor of $p$ is among the polynomials returned for this $n$, up to the choice
of representative when the eigenspace $V_q$ of Section \ref{pencilsec} has
dimension at least two. The same holds if {\bf (C2)} is applied to every
family whose extactic $E_V(D)$ does not vanish identically.
\end{prop}

\noindent
{\bf Proof:} $(i)$ For each $w \in W$, Theorem \ref{facedic} places $p$ in one
of its two alternatives. In alternative $(i)$ the pair $(p^w,q^w)$ belongs to the
list of Corollary \ref{facefinite}, because $\deg p \le n$ bounds the exponent
vectors in case $(a)$ and the attainable values of $\nu_w(p)$ in case $(b)$ of
Theorem \ref{facestruct}; in alternative $(ii)$ the single branch of that
alternative is the right one. Choose, for every $w$, the branch realised by
$(p,q)$. Every coefficient of $q$ prescribed by these branches equals the
corresponding coefficient of the true cofactor, so no two of them conflict and
the combination survives the compatibility test of step 4; and $p$ satisfies
every linear condition that the branches impose on the coefficients of $p$
(Remark \ref{whatisfixed}), so $p \in V$.

$(ii)$ On the family of $(i)$ the pair $(v,a)$ of coordinates of $(p,q)$ is a
solution of the reduced system $D(p)=q\,p$, so it belongs to any complete
description of the solution set, and the irreducible factors of $p$ are
returned at step 7; if the solution set is positive dimensional beyond scaling,
its members are the elements of $V_q \cap V$ and $p$ is one of them. For
{\bf (C2)}, $p \in V$ divides $E_V(D)$ by Pereira's theorem \cite{Per}
whenever the latter is not identically zero. Any further device that only
discards cofactors violating Theorem \ref{spectral} keeps the true one, since
Theorem \ref{spectral} holds for it. $\,\,\,\Box$

\medskip

Proposition \ref{complete} is a statement about the algorithm, not about the
implementation. The implementation bounds the cost of each closing device by the
thresholds listed in Section \ref{implsec} ({\tt extcap}, {\tt maxpar},
{\tt bilincap}, {\tt specbudget}, {\tt specnodes}, and time limits), and these
thresholds are heuristics that trade completeness for time: with them, a family
compatible with $p$ may be left unclosed. Example 3 (Section \ref{failsec}) is
such a case.

%%%%%%%%%%%%%%%%%%%%%%%%%%%%%%%%%%%%%%%%%%%%%%%%%%%%%%%%%%%%%%%%%%%%%
\section{Implementation and experiments}
\label{exsec}

\subsection{Implementation}
\label{implsec}

$SCoPe$ is implemented as a Maple package, {\tt SCoPe.mpl}, distributed with
this paper together with the drivers {\tt Rodada\_v15.mpl} and
{\tt Rodada\_v15b} (one file per run) that produce every figure of this
section. An earlier prototype, written independently in
Python on top of the {\tt sympy} library, served as an internal cross-check
during development and is not distributed; the two agree exactly on the first
three stages -- the set $S$ of Theorem \ref{newtonbound}, the weights and branch
counts of Theorems \ref{facedic} and \ref{facestruct}, the finite singular
points and the eigenvalue conditions of Theorem \ref{spectral}, and the number of
face families surviving step 4 -- on all nine benchmarks, and the package's
{\tt Test} procedure checks those values. A short SymPy script, also
distributed, re-verifies without a Maple licence the certificates on which the
tables rest: the sets $S$ of Table \ref{tabnewton}, the Darboux polynomials and
cofactors of Table \ref{tabmain}, the singular points of the smaller fields, and
Example \ref{ex1}.

The implementation bounds the cost of each closing device by the following
parameters of its main procedure, with the defaults used in Table
\ref{tabmain}: {\tt extcap}$\,=4$ (largest $N'$ for which {\bf (C2)} is
attempted); {\tt maxpar}$\,=8$ (largest kernel dimension accepted by
{\bf (C3)}); {\tt specbudget}$\,=6$ (largest $k$ for which {\bf (C1)} is
attempted) and {\tt specnodes}$\,=60\,000$ (node cap of its search);
{\tt irlsiters}$\,=50$ (passes of {\bf (C5)}); {\tt bilincap}$\,=24$ (largest
$N'+k$ for which {\bf (C4)} is attempted); {\tt steptime}$\,=20$ s (time limit
of each step on a family) and {\tt timebudget}$\,=300$ s (time limit of the
whole run; it was raised to $600$ s for Table \ref{tabmain}). By Proposition \ref{complete} these thresholds, and not the face stage, are the source
of incompleteness for a fixed $n$.

Two points about the numbers. First, numerics enter the algorithm only in
devices {\bf (C1)} and {\bf (C5)}, and only to {\em propose} a cofactor: every
proposal is reconstructed over $\Q$ and then {\em certified exactly}, by checking
$D(p)-q\,p=0$ symbolically. No result below depends on floating point
arithmetic. Second, all the timings of this section were taken with the
distributed package, in Maple 17 on a notebook with an AMD Ryzen 7 (5000 series)
processor. The column ``churn'' of Table \ref{tabmain} reports cumulative
allocation -- the total memory churned by the call, not the peak footprint;
over the nine default runs the kernel's footprint itself peaked at $4.0$ GB.

\subsection{Results}

Table \ref{tabmain} collects the behaviour of the algorithm on the benchmark
vector fields of \cite{Nosjde2021}, several of which originate in Kamke's
collection \cite{Kam}. We list the number $|S|$ of cofactor
unknowns left by Theorem \ref{newtonbound} (against the $d(d+1)/2$ of the MUC),
the number of face families surviving step 4, the number $\mu$ of finite
singular points, the running time and memory, and the Darboux polynomials
returned. For orientation, the quadratic system that the MUC would have to
solve for the same pair $(d,n)$ carries $(n+1)(n+2)/2 + d(d+1)/2$ unknowns,
that is $38$, $34$, $174$, $148$, $49$, $36$, $164$, $18$ and $25$
respectively, whereas the linear systems actually solved by $SCoPe$ never
exceeded a couple of dozen unknowns.

\begin{table}[h]
{\begin{center} {\scriptsize
\setlength{\tabcolsep}{1.5pt}
\begin{tabular}{|c|c|c|c|c|c|c|c|c|c|c|}
\hline
Ex. & $d$ & $n$ & $\frac{d(d+1)}{2}$ & $|S|$ & fam. & $\mu$ & time & churn & closed by & Darboux polynomials returned \\
\hline
Sec. 2.3 & 7 & 3 & 28 & 10 & 13 & 11 & 1.9 s & 0.1 GB & C2:11, C3:1 &
 $x$, $y$, $x-y^3$, $xy^2-1$ \\
\hline
1 & 7 & 2 & 28 & 16 & 2 & 11 & 1.0 s & 0.06 GB & C2:1, C4:1 & $x-y^2$, $4xy-3$ \\
\hline
3 & 17 & 5 & 153 & 37 & 3 & 28 & 28.7 s & 0.7 GB & -- & {\em none} (Section \ref{failsec}) \\
3$^\ddagger$ & & & & & & & 20.5 s & 0.8 GB & C2:1 & $x-y^4$ \\
\hline
5 & 15 & 6 & 120 & 13 & 83 & 15 & 27.6 s & 1.1 GB & C2:41, C4:5 &
 $y$, $y^4-4xy-3$, $y^6-3x$ \\
\hline
7 & 6 & 6 & 21 & 3 & 385 & 0 & 64.8 s & 2.3 GB & lin:56 &
 $x$, $x^4y^2-2x^3y+x^2+3$ \\
\hline
8 & 6 & 4 & 21 & 12 & 19 & 15 & 105.8 s & 7.0 GB & C2:4, C4:5 &
 $x-y$, $x^2+y-1$, $x^4+x^3-x^2y+xy-x+y-1$ \\
\hline
9 & 16 & 6 & 136 & 49 & 1235 & 85 & 606 s$^\dagger$ & 17 GB & -- & {\em none} (Section \ref{c5sec}) \\
9$^\ddagger$ & & & & & & & 2406 s & 105 GB & C2:1 & $2x^6+x^2y-2y^4$ \\
\hline
10 & 2 & 4 & 3 & 2 & 26 & 3 & 1.3 s & 0.05 GB & lin:12 &
 $x$, $y^4+2xy^2+x^2-6xy$, $y^4+2xy^2-y^3+x^2-9xy+\frac{27}{4}x$ \\
\hline
11 & 4 & 4 & 10 & 10 & 13 & 1 & 176.6 s & 13 GB & C2:3, C4:3 & $x-y$ \\
\hline
\end{tabular} }
\end{center}}
\caption{\footnotesize $SCoPe$ on the benchmarks of \cite{Nosjde2021}, with the
distributed package in Maple 17 on an AMD Ryzen 7 notebook, default parameters
of Section \ref{implsec} and a time budget of $600$ s. Here $|S|$ is the number of
cofactor unknowns left by Theorem \ref{newtonbound}, ``fam.'' the number of face
families surviving step 4, $\mu$ the number of finite singular points, and
``churn'' the cumulative allocation. ``Closed by'' counts the families closed by
each device of Section \ref{closing}, in the order in which the devices are
tried (``lin'': linear solve, no interior coefficient free); families whose
reduced space is $\{0\}$ are discarded before this stage and are not counted.
The rows marked $^\ddagger$ use {\tt extcap}$\,=5$ (and, for example 9,
{\tt steptime}$\,=900$ s and a budget of $7200$ s). $^\dagger$ Time budget
exhausted. Every polynomial listed was certified exactly, and no run returned
anything that was not a Darboux polynomial. In examples Sec. 2.3, 1, 5, 7, 8 and
10 the complete set of Darboux polynomials entering the integrating factor of
\cite{Nosjde2021} is recovered with the default parameters, up to the
irrelevant scalar factors and, in example 8, up to the choice of representative
in a pencil (Section \ref{pencilsec}); in example 11 -- which
\cite{Nosjde2021} explicitly places outside the scope of its algorithms, and
whose integrating factor is $R_0=\exp\!\big(-(x^2-y^2)^2\big)$ -- the algorithm
nevertheless returns the genuine Darboux polynomial $x-y$, with cofactor
$-4\left[(x-y)^2(x+y)+1\right]$. Examples 3 and 9 need {\tt extcap}$\,=5$
(Sections \ref{c5sec} and \ref{failsec}).}
\label{tabmain}
\end{table}

The cost is concentrated in one place. Stages 1--3 are cheap and predictable:
the face stage takes $9.1$ s on example 9, its worst case, and under half a
second on six of the nine. The closing devices {\bf (C2)} and {\bf (C3)} are
linear algebra and are cheap as well. What is expensive is the last-resort
bilinear solve of Section \ref{closing}: examples 8 and 11, where it fires on
most families, account for the two largest times and for the two largest
memory figures among the default runs, and with an earlier version of the
package both dropped below two seconds when it was disabled -- at the price, in
example 8, of losing the third polynomial. That is the practical trade-off the
implementation exposes as a parameter. The other expensive item is the extactic
{\bf (C2)} on a five-dimensional reduced space, which is what examples 3 and 9
require: cheap on example 3 ($20$ s), it dominates the $40$ minutes of
example 9, whose extactic determinants have total degree about $170$.

\subsection{Undetermined coefficients, with and without the Newton bound}
\label{mucsec}

To separate the gain of Theorem \ref{newtonbound} from the gain of the rest of
$SCoPe$, we ran the method of undetermined coefficients itself on the benchmarks:
the quadratic system $D(p)=q\,p$ at the same $(d,n)$, with $p$ normalised by a
fixed linear form, solved by a Gr\"obner basis in Maple 17 with a time limit of
$600$ s per basis, once with $q$ ranging over all monomials of degree $\le d-1$
(plain MUC) and once with $q$ restricted to the set $S$ of Theorem
\ref{newtonbound} (MUC + Newton).

\begin{table}[h]
{\begin{center} {\footnotesize
\begin{tabular}{|c|c|c|c|c|}
\hline
Ex. & unknowns, plain & plain MUC & unknowns, + Newton & MUC + Newton \\
\hline
Sec. 2.3 & 38 & $>600$ s & 20 & 0.1 s \\
1 & 34 & $>600$ s & 22 & 0.6 s \\
3 & 174 & not finished$^*$ & 58 & $>600$ s \\
5 & 148 & not finished$^*$ & 41 & 0.5 s \\
7 & 49 & not finished$^*$ & 31 & 0.3 s \\
8 & 36 & $>600$ s & 27 & 23.4 s \\
9 & 164 & $>600$ s & 77 & 448 s \\
10 & 18 & 0.6 s & 17 & 0.0 s \\
11 & 25 & 147 s & 25 & 144 s \\
\hline
\end{tabular} }
\end{center}}
\caption{\footnotesize The method of undetermined coefficients with a Gr\"obner
basis (Maple 17, $600$ s per basis), with $q$ unrestricted and with $q$
restricted to the Newton set $S$. ``$>600$ s'': stopped by the time limit.
$^*$The compiled Gr\"obner engine does not always honour the time limit; these
runs were stopped by hand, after more than an hour for example 5.}
\label{tabmuc}
\end{table}

Two things stand out in Table \ref{tabmuc}. First, the Newton bound alone turns
systems that the Gr\"obner engine does not finish into systems it solves in
under a second: on every benchmark where the plain MUC fails, the restricted
one succeeds, except example 3 (on example 11 the Newton set is the whole
triangle, $|S|=d(d+1)/2$, and the two runs coincide). This is a measure of the value of Theorem
\ref{newtonbound} in itself, independent of everything else in the paper.
Second, on the small benchmarks the restricted MUC is faster than $SCoPe$ (on
Sec. 2.3, $0.1$ s against $1.9$ s). Two caveats keep the comparison honest. A
Gr\"obner basis different from $\{1\}$ certifies only that a Darboux polynomial
of degree $\le n$ exists; extracting it is a further step, which $SCoPe$ does
not need. And the restricted MUC does not finish on example 3, which the face and
extactic stages close in $20$ seconds. The two methods are therefore
complementary, and the Newton bound is the ingredient they share.

\subsection{Random fields with planted invariant curves}
\label{randsec}

The benchmarks of \cite{Nosjde2021} were built to be integrable, and most of them
are (see \cite{Note}). As a check that does not rely on that structure, we
generated vector fields of the form
$$
D \;=\; h\,\big(F_y\,\partial_x - F_x\,\partial_y\big) + F\,\big(u\,\partial_x + v\,\partial_y\big),
\qquad F=f_1f_2 ,
$$
with $f_1,f_2,h,u,v$ sparse random polynomials with integer coefficients in
$[-3,3]$ and a fixed seed per case, so that $f_1$ and $f_2$ are invariant by
construction while the field has, in general, no Darboux integrating factor.
$SCoPe$ was run with the default parameters and a budget of $600$ s, and the MUC
(unrestricted, Gr\"obner basis, $300$ s) on the same $(d,n)$.

\begin{table}[h]
{\begin{center} {\footnotesize
\begin{tabular}{|c|c|c|c|c|c|c|}
\hline
case & $d$ & $n$ & $|S|$ & fam. & $SCoPe$ ($f_1$, $f_2$ found) & plain MUC \\
\hline
1 & 5 & 2 & 14 & 60 & 16.8 s (both) & 35.1 s \\
2 & 6 & 3 & 14 & 88 & 39.1 s (both) & 162.9 s \\
3 & 4 & 2 & 9 & 13 & 229.2 s (both) & 1.1 s \\
4 & 5 & 2 & 14 & 27 & 8.4 s (both) & 28.9 s \\
5 & 7 & 3 & 25 & 231 & 185.2 s (both) & $>300$ s \\
6 & 3 & 1 & 6 & 3 & 0.5 s (both) & 0.0 s \\
7 & 6 & 3 & 18 & 79 & 47.3 s (both) & 169.6 s \\
8 & 6 & 3 & 11 & 155 & 195.0 s (both) & $>300$ s \\
9 & 4 & 2 & 9 & 20 & 206.5 s (both) & 1.2 s \\
10 & 5 & 2 & 12 & 24 & 6.7 s (both) & 23.5 s \\
11 & 7 & 3 & 22 & 71 & 36.4 s (both) & $>300$ s \\
12 & 4 & 2 & 9 & 6 & 124.2 s (both) & 1.0 s \\
\hline
\end{tabular} }
\end{center}}
\caption{\footnotesize $SCoPe$ and the unrestricted MUC on random fields with two
planted invariant curves (Maple 17, same machine as Table \ref{tabmain}).}
\label{tabrand}
\end{table}

$SCoPe$ returns both planted curves in all twelve cases, and nothing that is not
a Darboux polynomial. Its running time is not monotone in the size of the field:
the three fields of degree $4$ (cases 3, 9 and 12) take two to four minutes (the
log of these runs does not record which device consumed the time), while the
plain MUC solves them in about a second. Conversely, the MUC does not finish
cases 5, 8 and 11, of degrees $6$ and $7$, within its limit. Together with Section \ref{mucsec}, this is the
picture we would offer a user: the restricted MUC first on small fields, $SCoPe$
when the quadratic system stops being affordable.

\subsection{Pencils: example 8 revisited}
\label{pencilsec}

Example 8 is worth following through, because at first sight it looks like a
failure and is in fact a success. The algorithm returns
$$
x-y, \qquad x^2+y-1, \qquad p_2 := x^4+x^3-x^2y+xy-x+y-1,
$$
whereas the Darboux polynomial recorded in \cite{Nosjde2021} for this field is
$p_1 := x^4+y^2-1$, which is not in the list. But $p_1$ and $p_2$ have the
{\em same} cofactor,
$$
q \;=\; -2\left(2x^5-2x^4+4x^3y-2x^3+3x^2y-2xy^2+y^2-y\right)
  \;=\; \tfrac12\,\dv(D),
$$
because the eigenspace
$$
V_q \;=\; \{\,P : \deg P \le 4,\ D(P)=qP\,\}
$$
is {\em two}-dimensional, spanned by $(x-y)(x^2+y-1)$ and $x^4+y^2-1$; indeed
$p_2 = p_1 + (x-y)(x^2+y-1)$. So the cofactor was prescribed correctly, and
the final linear solve simply returned a different member of the pencil.

This is not an accident of the example but a structure worth exploiting. If
$\dim V_q = m \ge 2$ with basis $V_1,\dots,V_m$, then for any two independent
members
$$
D\!\left(\frac{V_i}{V_j}\right)
 = \frac{V_j\,D(V_i)-V_i\,D(V_j)}{V_j^2}
 = \frac{V_j\,qV_i-V_i\,qV_j}{V_j^2} = 0,
$$
so the ratio is a {\em rational first integral}; and if moreover $m\,q=\dv(D)$,
then the Prelle--Singer relation $\sum_i n_iq_i+\dv(D)=0$ holds with every
$n_i=-1$, so $1/(V_1\cdots V_m)$ is an integrating factor. Both happen here,
and give for example 8
$$
H \;=\; \frac{x^4+y^2-1}{(x-y)(x^2+y-1)},
\qquad
R_0 \;=\; \frac{1}{(x-y)\,(x^2+y-1)\,(x^4+y^2-1)},
$$
with $D(H)=0$ and $D(R_0)+\dv(D)R_0=0$, both verified symbolically. A rational
first integral is strictly more than a Liouvillian one, so on this field
$SCoPe$ returns more than the algorithms of \cite{Nosjde2021} were asked for.
Detecting the situation costs one linear solve per Darboux polynomial found --
compute its cofactor, then the full eigenspace $V_q$ in degree $\le n$ -- and
the implementation now does it after every run. Of the nine benchmarks,
example 8 is the only one with $\dim V_q \ge 2$.

\subsection{Example 9: consensus and the extactic}
\label{c5sec}

Example 9 is the hardest of the nine, and it is the one on which the closing
devices are best compared. The relevant numbers are these. The field has
$\mu=85$ finite singular points, and the face stage leaves $k=35$ interior
coefficients of the cofactor free. The curve $2x^6+x^2y-2y^4=0$ passes through
$33$ of the singular points: $32$ simple points, at which the cofactor does not
vanish, and the origin, a triple point of the curve at which the linear part of
$D$ vanishes, so that $q(0)=0$ by Theorem \ref{spectral}. The true cofactor
therefore {\em vanishes at $53$ of the $85$ singular points} -- the $52$ off the
curve, in accordance with Corollary \ref{spec0}, and the origin. The linear
system $c+Ba=0$ of Section \ref{closing} holds on $62\%$ of its rows, and $B$
has rank $35=k$ already on those $53$ rows, so they determine $a$ uniquely, with
$18$ rows to spare.

Of the $1235$ families, exactly two prescribe boundary coefficients of $q$ that
agree with the true cofactor. They differ only at the weight $w=(1,2)$: one
carries the true $w$-leading form of $p$ there, and its reduced space is
$$
V=\langle\, xy^3,\; x^2y^2,\; x^3y,\; x^4y,\; 2x^6+x^2y-2y^4 \,\rangle ,
$$
of dimension $5$ and containing $p$, as Proposition \ref{complete} requires;
the other prescribes a wrong face of $\New(p)$ and has $V=\{0\}$. On the first,
iteratively reweighted least squares returns the consensus set of size $53$ and
the coefficients to $14$ significant figures, from which the cofactor is
reconstructed over $\Q$ exactly; the linear problem $D(p)=q\,p$, solved in the
full space of degree $\le 6$ ($28$ unknowns), returns
$$
p = 2x^6+x^2y-2y^4 ,
$$
the Darboux polynomial of \cite{Nosjde2021}. In the Python prototype this
sweep of all $1235$ families takes $167$ seconds.

With the default parameters none of the other devices fires on the correct
family, and the reasons are instructive. {\bf (C2)} is not attempted because
$N'=5$ exceeds {\tt extcap}$\,=4$; {\bf (C4)} is not attempted because
$N'+k=40$ exceeds {\tt bilincap}$\,=24$; and {\bf (C3)} gives up because its
kernel -- $80$ equations in $180$ unknowns, kernel of dimension $101$ -- exceeds
{\tt maxpar}$\,=8$, although the projection of that kernel onto the
$v$-coordinates is only two-dimensional, spanned by $p$ and $x^2y^2$, so that
the projected version of {\bf (C3)} described in Section \ref{closing} would
close the family by a two-term check. The spectral search {\bf (C1)}, finally,
would have to distribute a total vanishing budget
$\sum_s \ord_s(p)=35$ over $85$ points before it saw anything, and exhausts any
reasonable node cap long before that.

In the distributed Maple package, however, {\bf (C5)} does not close the
family. With the default parameters the run exhausts its time budget after $62$
of the $371$ families whose reduced space is non-zero and returns nothing
(Table \ref{tabmain}); with a budget of $7200$ s it sweeps all $371$ of them in
$2488$ s and still closes none. The consensus computation is thus the step on
which the two implementations disagree, and we leave its tuning in Maple (its
time limit, four times {\tt steptime}, and its least squares in hardware floats)
to a later version of the package. What does close the family in Maple is
{\bf (C2)}: with {\tt extcap}$\,=5$ the extactic of the five-dimensional space
$V$ above is computed, and it contains $p$, as Pereira's theorem requires; the
whole run then takes $2406$ s (Table \ref{tabmain}). Example 9 is therefore not
a case in which only one device can work, but one in which no device works
within the default thresholds of the Maple package, and two different devices
work once one threshold is relaxed.

\subsection{Example 3: what the spectrum cannot do}
\label{failsec}

Example 3 is the only benchmark on which $SCoPe$, with the default parameters,
returns nothing. The field has $d=17$ but only $\mu=28$ finite singular points,
while the face stage leaves $k=31$ interior coefficients of the cofactor free;
the $28\times 31$ evaluation matrix $B$ has rank $26<k$, so by Corollary
\ref{overdet} the finite spectrum alone cannot determine the cofactor, and
{\bf (C1)} and {\bf (C5)} cannot close the families. This is a property of the
spectral data, not of the search: for the Darboux polynomial $p=x-y^4$ of that
field, whose cofactor vanishes at $20$ of the $28$ singular points, imposing
$q(s_j)=0$ at exactly those $20$ points -- that is, granting an oracle the
correct consensus set -- still leaves a $12$-dimensional space of admissible
cofactors; for the companion $p=2xy^4-3$, whose cofactor vanishes at {\em all}
$28$, the same computation leaves a $5$-dimensional space.

The miss is, however, a matter of the thresholds of the implementation and not
of the method. The face family compatible with $x-y^4$ has the reduced space
$$
V=\langle\, 1,\; y,\; y^2,\; y^3,\; x-y^4 \,\rangle ,
$$
of dimension $N'=5$, and its extactic $E_V(D)$, a polynomial of total degree
$170$ which does not vanish identically, is divisible by $x-y^4$ by Pereira's
theorem, so that factoring it returns $x-y^4$. Device {\bf (C2)} therefore closes
that family; it was not attempted only because $N'=5$ exceeds the default
{\tt extcap}$\,=4$. With {\tt extcap}$\,=5$ the package returns $x-y^4$ in
$20.5$ s (Table \ref{tabmain}); the companion $2xy^4-3$ is not returned.

What the spectral devices lack on example 3 is not a better search but more
equations, and there are two natural sources. The first is the singular points
{\em at infinity}: $\New(D)$ has a long thin shape for this field, the
projective line at infinity is invariant, and the spectral analysis there is the
same computation carried out in the other charts -- an extension of Theorem
\ref{spectral} that we have not pursued here but which is standard in the work
of Demina \cite{Dem} and of Graf von Bothmer \cite{vB}. The second is the
sub-leading terms of the face expansions: given the leading pair $(p^w,q^w)$,
the successive quasi-homogeneous layers of $D(p)=q\,p$ form a triangular chain,
each link of which is linear in the new unknowns, an idea already exploited in a
birational disguise by Ferragut and Gasull \cite{FeGa}. Either would add
constraints of exactly the kind the field is short of. We regard these as the
natural next steps.

\subsection{A worked example}

We follow the vector field of Example \ref{ex1} -- that is, the one used in
Section 2.3 of \cite{Nosjde2021} -- through the algorithm, with degree bound
$n=3$. Recall that its integrating factor is
$$
R_0 = \frac{y}{(xy^2-1)\,(x-y^3)^2},
$$
so that the Darboux polynomials to be found are $y$, $xy^2-1$ and $x-y^3$.

\begin{enumerate}

\item {\bf Newton bound.} $\New(D)=\conv\{(0,1),(0,6),(2,0)\}$ carries $10$
lattice points, against the $28$ monomials of degree $\le 6$ that the MUC would
have to carry. The quadratic system of the MUC would have
$10 + 28 = 38$ unknowns.

\item {\bf Weights.} The outer normals of $\New(D)$, together with the three
standard weights, give
$$
W = \{\,(-1,-2),\;(-1,0),\;(0,1),\;(1,0),\;(1,1),\;(3,1)\,\}.
$$
The corresponding numbers of alternatives (Corollary \ref{facefinite}, plus the
degenerate branch) are $13$, $20$, $9$, $9$, $9$ and $11$.

\item {\bf Face families.} Of the $13 \cdot 20 \cdot 9 \cdot 9 \cdot 9 \cdot 11
= 2\,084\,940$ formal combinations, only $13$ survive the compatibility test of
step 4; the traversal visits $212$ nodes. Each surviving family prescribes
$8$ of the $10$ coefficients of $q$, leaving $k=2$ interior coefficients free,
and cuts the space in which $p$ is sought from $\dim\C[x,y]_{\le3}=10$ down to
between $1$ and $10$, most often to $1$.

\item {\bf Closing.} $D$ has $11$ finite singular points, namely the origin,
the five points $(0,\zeta)$ with $\zeta^5=1$, and five points on the curve
$xy^2=1$. It is instructive to look at the spectral data there: at $(1,1)$ the
eigenvalues are $-5$ and $0$, two invariant curves cross there, $x=y^3$ (tangent
to the eigenvector of $-5$) and $xy^2=1$ (tangent to the eigenvector of $0$), and
the cofactor of $y(x-y^3)(xy^2-1)$ takes the value $-5=1\cdot(-5)+1\cdot 0$, in
accordance with Theorem \ref{spectral} for a curve of multiplicity two at that point. At the five
points $(0,\zeta)$ one has $\dv(D)=5\zeta(1-\zeta^5)=0$, so $\lambda_2=-\lambda_1$
there and Corollary \ref{spec0} imposes nothing; consistently, the curve does not
pass through them. Of the thirteen families, eleven are closed by the extactic
of the reduced space {\bf (C2)}, one by the lifting {\bf (C3)}, and one is not
closed at all -- which costs nothing here, since the Darboux polynomials it
would have carried are found from the other branches. (The counts record which
device closed each family first, in the order the devices are tried; on this
field the spectrum is never called upon, whereas on example 9 the correct family
is closed by {\bf (C5)} in the Python prototype and by {\bf (C2)}, with
{\tt extcap}$\,=5$, in the Maple package. That is the reason several devices
are tried on each family.)

\item {\bf Output.} The algorithm returns the four irreducible Darboux
polynomials
$$
y,\qquad x-y^3,\qquad xy^2-1,\qquad x,
$$
i.e. the three needed for $R_0$ plus the extra invariant line $x=0$, in
under two seconds of total running time.

\end{enumerate}

It is worth contrasting this with the route followed in \cite{Nosjde2021} for the
same vector field. There one first had to produce the associated field $D_1$ --
in that paper $M_1=-y(-y^5+3xy^2-2)$, $N_1=-7xy^5+x^2y^2+5y^3+x$ -- by solving
two auxiliary systems, then compute the cofactors from the linear relation
$D_0(q_1)-D_1(q_0)=q_0F_0+q_1F_1$, and only then the Darboux polynomials; and,
as remarked there, the cofactors came out with three undetermined constants
$a_3$, $a_{12}$, $a_{15}$, so that the last step was not linear after all.
$SCoPe$ needs neither $D_1$ nor those undetermined constants.

%%%%%%%%%%%%%%%%%%%%%%%%%%%%%%%%%%%%%%%%%%%%%%%%%%%%%%%%%%%%%%%%%%%%%
\section{Conclusion}
\label{conclu}

The computational difficulty of the Darboux--Prelle--Singer approach is
concentrated in a single place: the equation $D(p)=q\,p$ is quadratic because
$p$ and $q$ are unknown at the same time. In this paper we have argued that the
second of these unknowns is not really a continuum. Three results make
this precise: the Newton bound of \cite{ChezeSparse}, the face equations, and
the spectral conditions, which extend a theorem of \cite{ChGiGr}.

The Newton bound of Theorem \ref{newtonbound}, $\New(q) \subseteq \New(D)$, which
is Proposition 6 of \cite{ChezeSparse}, is
unconditional, costs nothing to compute, refines the classical bound
$\deg q \le d-1$, and is sharpest exactly for the sparse high-degree vector
fields that defeat the method of undetermined coefficients; on the benchmarks of
\cite{Nosjde2021} it removes up to $89\%$ of the cofactor unknowns, and at least
a third of them in every case but one.
It also gives a proof of the heuristic relation between the supports of a
cofactor and of $\dv(D)$ that we had only observed empirically in
\cite{Nosjde2021}.

The face equations of Theorems \ref{facedic} and \ref{facestruct} then prescribe
the coefficients of $q$ on the whole boundary of that polytope, up to a finite
and explicitly computable choice, and simultaneously prescribe the Newton
polytope of $p$ together with its boundary coefficients -- which is what makes
the space in which $p$ is sought collapse, often to one or two dimensions.

Finally the spectral conditions of Theorem \ref{spectral}, which extend
Theorem 13 of \cite{ChGiGr} to arbitrary singular points, attack the interior:
at every finite singular point the cofactor may only take one of finitely many
values, dictated by the eigenvalues of the linearisation and by the order of
vanishing of $p$ there.

Put together, these turn one large quadratic system into a finite enumeration of
much smaller problems, linear whenever no interior coefficient of the cofactor
is left free and complete for each degree bound when the closing step is
carried out exactly (Proposition \ref{complete}); this is the $SCoPe$ semi
algorithm of Section \ref{algsec}.
Three structural remarks seem worth repeating. First, the polynomial Linear
Prelle--Singer method of \cite{LPS} is exactly the branch $q=\dv(D)$ of this
scheme (Proposition \ref{lpsthm}), and its rational, algebraic and Jacobi-multiplier
forms are prescriptions of the same kind (Remark \ref{lpsvariants}); $SCoPe$
replaces a single guess by the complete list of admissible cofactors. Second, $SCoPe$ dispenses with the associated vector field
$D_1$ of \cite{Nosjde2021}, whose construction was itself one of the two
expensive steps there. Third, Remark \ref{adapted} offers an explanation for an observation left
unexplained in \cite{Nosjde2021}: the sought polynomial appeared in the
solution of the linear system there whenever the solver's pivoting happened to
produce a basis adapted to a flag that can be described canonically, and on
the benchmarks the sought member of that linear system is the one whose values
at the finite singular points are sparsest.

The implementation reported in Section \ref{exsec}, with its default
thresholds, recovers the Darboux polynomials entering the integrating factor
in six of the eight benchmark vector fields of \cite{Nosjde2021} that possess
them, in times between one second and under two minutes, and returns a genuine
Darboux polynomial even for the example that \cite{Nosjde2021} places outside
the scope of its algorithms. The remaining two, examples 3 and 9, are closed
once the dimension threshold of the extactic device is raised from $4$ to $5$,
in $20$ seconds and $40$ minutes respectively. On example 8 the algorithm does
more than was asked: the prescribed cofactor has a two-dimensional eigenspace,
which yields a rational first integral and an integrating factor in closed form
(Section \ref{pencilsec}). Example 9 -- the hardest of the nine, with $85$
singular points and $35$ free cofactor coefficients -- illustrates the
robust-regression reading of the spectral conditions: the cofactor vanishes at
$53$ of those $85$ points, so the conditions that determine it hold on a $62\%$
majority, and a consensus fit recovers it without any search (Section
\ref{c5sec}); in the Maple package that step still needs tuning, and the family
is closed by the extactic instead. On example 3 the finite spectrum cannot
determine the cofactor -- the evaluation matrix has rank $26$, below the $31$
free coefficients, so the hypothesis of Corollary \ref{overdet} is violated --
and it is the extactic of the five-dimensional reduced space of the right family
that contains $x-y^4$ (Section \ref{failsec}). Finally, the method of
undetermined coefficients restricted by the Newton bound alone (Section
\ref{mucsec}) solves in under a second systems on which the unrestricted method
does not finish, which isolates the contribution of Theorem \ref{newtonbound};
and on random fields with planted invariant curves and no integrating factor,
$SCoPe$ returns both curves in every case tried (Section \ref{randsec}).
For the spectral devices, three ways of supplying missing equations present
themselves. Two of them -- the points at infinity, and the sub-leading terms of
the face expansions -- are described at the end of Section \ref{exsec}. The
third cuts across the second structural remark above: on example 3 the route
{\em through} $D_1$ determines the answer, by a condition that is not spectral
and is therefore untouched by Corollary \ref{overdet} \cite{Note}; turning it
into a procedure is the subject of a companion work.

Two further directions suggest themselves. The first is the systematic use of
the sub-leading terms of the face expansions: given the leading pair
$(p^w,q^w)$, the successive quasi-homogeneous layers of $D(p)=q\,p$ form a
triangular chain, each link of which is linear in the new unknowns, an idea
already exploited in a birational disguise by Ferragut and Gasull \cite{FeGa}.
The second is the extension to $\R^3$: Theorems \ref{newtonbound} and
\ref{facedic} are stated in a form that carries over verbatim to $n$ variables,
and Theorem \ref{spectral} becomes $q(s)=\sum_i k_i\lambda_i$ with
$\sum_i k_i = \ord_s(p)$. A first three-dimensional instance of the principle
already exists: for rational second-order equations with two first integrals
of the class $L_S$, the Darboux polynomials of the Cartan field whose cofactors
are prescribed by the $S$-functions are obtained by linear solves and assemble
into a rational inverse Jacobi multiplier \cite{LPS} (Remark
\ref{lpsvariants}). Combining that mechanism with the three-dimensional
analogues of the results of this paper is the natural next step, and we intend
to pursue it in future work.

%%%%%%%%%%%%%%%%%%%%%%%%%%%%%%%%%%%%%%%%%%%%%%%%%%%%%%%%%%%%%%%%%%%%%
\section*{Declarations}

\noindent
{\bf Data and code availability.} The Maple~17 package {\tt SCoPe.mpl}, the
drivers {\tt Rodada\_v15.mpl} and {\tt Rodada\_v15b} that run the experiments of Section \ref{exsec},
the companion note \cite{Note}, and a SymPy script that re-verifies the certificates of Tables \ref{tabnewton}
and \ref{tabmain} without a Maple licence, are provided as ancillary files with the arXiv version of this paper (folder {\tt anc}). No other data were used.

\medskip\noindent
{\bf Declaration of competing interest.} The authors declare that they have no
known competing financial interests or personal relationships that could have
appeared to influence the work reported in this paper.

\medskip\noindent
{\bf Declaration of generative AI and AI-assisted technologies in the writing
process.} During the preparation of this work the authors used Claude
(Anthropic) to assist with independent symbolic verification of the
computations and with editing of the manuscript. After using this tool, the
authors reviewed and edited the content as needed and take full responsibility
for the content of the publication.

%%%%%%%%%%%%%%%%%%%%%%%%%%%%%%%%%%%%%%%%%%%%%%%%%%%%%%%%%%%%%%%%%%%%%

\end{document}